\documentclass[11pt]{article}
\usepackage[T1]{fontenc}
\usepackage{lmodern}
\usepackage{amsmath,amssymb,amsthm}
\usepackage[margin=1in]{geometry}
\usepackage{microtype}
\usepackage[hidelinks]{hyperref}

\newtheorem{theorem}{Theorem}
\newcommand{\qmin}{q_{\min}}
\allowdisplaybreaks[2]

\title{The sum of the largest and smallest adjacency eigenvalues\\
of triangle-free graphs}
\author{Dongxiu Cai, Zhengbo Chen and Xiao-Dong Zhang%
\thanks{Corresponding author. Email: \texttt{xiaodong@sjtu.edu.cn}.}\\[0.35em]
\small School of Mathematical Sciences, MOE-LSC, SHL-MAC\\
\small Shanghai Jiao Tong University, 800 Dongchuan Road, Shanghai 200240, P.R.~China}
\date{}

\begin{document}
\maketitle

\begin{abstract}
We prove that for every finite simple triangle-free graph \(G\) on \(n\ge 1\)
vertices, the sum of the largest and smallest adjacency eigenvalues is at most
\(7n/50\), as conjectured by Abiad, Kumar and Pragada. Equality holds precisely
for balanced blow-ups of the Higman--Sims graph. The proof applies the sharp
signless Laplacian bound to blow-ups whose part sizes are chosen by maximizing
a quadratic form.
\end{abstract}


\section{Introduction}

Let \(G\) be a finite simple graph on \(n\ge1\) vertices, with adjacency
matrix \(A_G\) and eigenvalues \(\lambda_1(A_G)\ge\cdots\ge\lambda_n(A_G)\).
The sum \(\lambda_1(A_G)+\lambda_n(A_G)\) is called the spectral bipartiteness
of \(G\)~\cite{AKP}. Brandt~\cite{Brandt} conjectured that this sum is at most
\(4n/25\) for regular triangle-free graphs. Balogh et al.~\cite{BCLNV}
proved a stronger bound of \(15n/94\) in the regular case as a consequence
of a bound on the least signless Laplacian eigenvalue. Abiad et al.
proposed the conjecture that \(\lambda_1(A_G)+\lambda_n(A_G)\le 7n/50\)
for every triangle-free graph \(G\) on \(n\) vertices~\cite[Conjecture~7.1(ii)]{AKP}.

A \emph{blow-up} of \(G\) replaces each vertex \(i\) by a possibly empty
independent set \(C_i\), with the \(C_i\) disjoint and at least one nonempty.
Vertices in distinct parts \(C_i,C_j\) are adjacent exactly when
\(\{i,j\}\in E(G)\). The blow-up is \emph{balanced} if all parts have
the same size.

The main aim of this paper is to prove the following theorem.

\begin{theorem}\label{thm:adjacency}
For every finite simple triangle-free graph \(G\) on \(n\ge 1\) vertices,
\begin{equation}\label{eq:goal}
\lambda_1(A_G)+\lambda_n(A_G)\le \frac{7}{50}n,
\end{equation}
with equality if and only if \(G\) is isomorphic to a balanced blow-up
of the Higman--Sims graph.
\end{theorem}

For a graph \(H\), let \(D_H\) be the diagonal matrix of vertex degrees
and write \(\qmin(H)\) for the least eigenvalue of the signless Laplacian
\(Q_H=D_H+A_H\). For regular graphs, \(\qmin(H)\) equals the spectral
bipartiteness. The proof of Theorem~\ref{thm:adjacency} uses the following
theorem.

\begin{theorem}[{\cite[Theorem~1]{CCZ}}]\label{thm:signless}
For every finite simple triangle-free graph \(H\) on \(N\ge 1\) vertices,
\(\qmin(H)\le 7N/50\).
\end{theorem}

The equality cases of Theorem~\ref{thm:signless} are the balanced blow-ups
of the Higman--Sims graph~\cite[Theorem~1 and Section~5]{CCZ-revised}.
To apply Theorem~\ref{thm:signless} to the adjacency eigenvalue sum of \(G\),
we construct blow-ups of \(G\) from a probability vector that maximizes
a quadratic form on \(V(G)\).

\section{Proof of Theorem~\ref{thm:adjacency}}

All vectors are real column vectors, and \(I\) denotes the identity
matrix of the size required by the expression in which it appears.

\begin{proof}[Proof of Theorem~\ref{thm:adjacency}]
Fix \(G\), write \(V=V(G)\), and set \(A=A_G\).
Define
\begin{equation}\label{eq:maximum}
m=\max\left\{
\boldsymbol{x}^{\mathsf T}(A+\lambda_n(A)I)\boldsymbol{x}:
\boldsymbol{x}\in\mathbb R^V,\ x_i\ge 0\ (i\in V),\
\sum_{i\in V}x_i=1
\right\}.
\end{equation}
The objective is continuous and its domain is compact and nonempty.
The Perron--Frobenius theorem gives \(\lambda_1(A)\ge|\lambda_n(A)|\)
and a nonzero nonnegative eigenvector of \(A\) for \(\lambda_1(A)\).
Normalize it to a vector \(\boldsymbol p\) with \(\sum_{i\in V}p_i=1\).
Then
\begin{align}
m
&\ge \boldsymbol p^{\mathsf T}(A+\lambda_n(A)I)\boldsymbol p
&&\text{(by \eqref{eq:maximum})}\notag\\
&=(\lambda_1(A)+\lambda_n(A))\sum_{i\in V}p_i^2
&&\text{(since \(A\boldsymbol p=\lambda_1(A)\boldsymbol p\))}\notag\\
&\ge\frac{\lambda_1(A)+\lambda_n(A)}{n}
&&\text{(by Cauchy--Schwarz).}\label{eq:lower}
\end{align}
We will show \(m\le 7/50\) by applying Theorem~\ref{thm:signless}
to blow-ups with part proportions approaching a maximizer in
\eqref{eq:maximum}.

Let \(\boldsymbol w\) be a maximizer in \eqref{eq:maximum}, and set
\(S=\{i\in V:w_i>0\}\). For distinct \(i,j\in S\) and
\(|t|<\min\{w_i,w_j\}\), the vector
\(\boldsymbol w+t(\boldsymbol e_i-\boldsymbol e_j)\) belongs to
the domain of \eqref{eq:maximum}, where \(\boldsymbol e_i\) denotes
the \(i\)-th coordinate vector. The objective at that vector is
\begin{align*}
&\bigl(\boldsymbol w+t(\boldsymbol e_i-\boldsymbol e_j)\bigr)^{\mathsf T}
 (A+\lambda_n(A)I)\bigl(\boldsymbol w+t(\boldsymbol e_i-\boldsymbol e_j)\bigr)\\
&\quad=m+2t(\boldsymbol e_i-\boldsymbol e_j)^{\mathsf T}
(A+\lambda_n(A)I)\boldsymbol w\\
&\qquad\quad+t^2(\boldsymbol e_i-\boldsymbol e_j)^{\mathsf T}
(A+\lambda_n(A)I)(\boldsymbol e_i-\boldsymbol e_j).
\end{align*}
Since this polynomial has a maximum at \(t=0\) in the indicated
interval, its linear coefficient is zero. Hence the coordinates of
\((A+\lambda_n(A)I)\boldsymbol w\) on \(S\) are equal. This also holds if
\(|S|=1\). For every \(i\in S\),
\begin{align}
\bigl((A+\lambda_n(A)I)\boldsymbol w\bigr)_i
&=\sum_{j\in S} w_j\bigl((A+\lambda_n(A)I)\boldsymbol w\bigr)_j
&&\text{(equal coordinates and \(\sum_{j\in S}w_j=1\))}\notag\\
&=\boldsymbol w^{\mathsf T}(A+\lambda_n(A)I)\boldsymbol w
&&\text{(since \(w_j=0\) off \(S\))}\notag\\
&=m.
\label{eq:stationary}
\end{align}

For each positive integer \(r\), put
\[
N_r=\sum_{j\in V}\lceil r w_j\rceil,\qquad
u_i^{(r)}=\frac{\lceil r w_i\rceil}{N_r}
=\frac{\lceil r w_i\rceil/r}{\sum_{j\in V}\lceil r w_j\rceil/r}
\xrightarrow[r\to\infty]{} \frac{w_i}{\sum_{j\in V}w_j}=w_i
\qquad(i\in V).
\]
Then \(u_i^{(r)}>0\) exactly for \(i\in S\).
Fix \(\varepsilon>0\) and choose \(r\) such that
\[
|u_i^{(r)}-w_i|\le \frac{\varepsilon}{n+|\lambda_n(A)|}
\qquad\text{for every }i\in V.
\]
For every \(i\in V\),
\begin{align}
&\bigl(A(\boldsymbol u^{(r)}-\boldsymbol w)\bigr)_i
     +\lambda_n(A)(u_i^{(r)}-w_i)\notag\\
&\quad=\sum_{j\in V} A_{ij}(u_j^{(r)}-w_j)
     +\lambda_n(A)(u_i^{(r)}-w_i)\notag\\
&\quad\ge -\frac{\deg_G(i)+|\lambda_n(A)|}{n+|\lambda_n(A)|}\,\varepsilon
&&\text{(by the choice of \(r\))}\notag\\
&\quad\ge-\varepsilon.
\label{eq:weight-error}
\end{align}

Let \(H_r\) be the blow-up of \(G\) with parts \(C_i\) of sizes
\(|C_i|=N_r u_i^{(r)}=\lceil r w_i\rceil\) for every \(i\in V\).
Then \(|V(H_r)|=\sum_{i\in V}|C_i|=N_r\). Any triangle in \(H_r\)
would use three distinct parts and give a triangle in \(G\).
Hence \(H_r\) is triangle-free.

For any column vector \(\boldsymbol z\) on \(V(H_r)\), we have
\begin{align*}
&\boldsymbol z^{\mathsf T}\frac{Q_{H_r}}{N_r}\boldsymbol z\\
&\quad=\frac{1}{N_r}\sum_{\{a,b\}\in E(H_r)}(z_a+z_b)^2
&&\text{(by the definition of \(Q_{H_r}\))}\\
&\quad=\frac{1}{N_r}\sum_{\{i,j\}\in E(G)}
       \sum_{a\in C_i}\sum_{b\in C_j}(z_a+z_b)^2
&&\text{(by the blow-up definition)}\\
&\quad=\sum_{i\in V}(A\boldsymbol u^{(r)})_i\sum_{a\in C_i}z_a^2\\
&\qquad\quad+\frac{2}{N_r}\sum_{\{i,j\}\in E(G)}
             \left(\sum_{a\in C_i}z_a\right)
             \left(\sum_{b\in C_j}z_b\right)
&&\text{(expanding and grouping by parts)}\\
&\quad\ge\sum_{i\in V}(A\boldsymbol u^{(r)})_i\sum_{a\in C_i}z_a^2
       +\frac{\lambda_n(A)}{N_r}\sum_{i\in V}
             \left(\sum_{a\in C_i}z_a\right)^2
&&\text{(by the Rayleigh bound)}\\
&\quad\ge\sum_{i\in V}(A\boldsymbol u^{(r)})_i\sum_{a\in C_i}z_a^2\\
&\qquad\quad+\frac{\lambda_n(A)}{N_r}\sum_{i\in V}|C_i|\sum_{a\in C_i}z_a^2
&&\text{(Cauchy--Schwarz, \(\lambda_n(A)\le0\))}\\
&\quad=\sum_{i\in V}\bigl((A\boldsymbol u^{(r)})_i+\lambda_n(A)u_i^{(r)}\bigr)
        \sum_{a\in C_i}z_a^2
&&\text{(since \(|C_i|=N_r u_i^{(r)}\))}\\
&\quad=\sum_{i\in S}\bigl((A\boldsymbol u^{(r)})_i+\lambda_n(A)u_i^{(r)}\bigr)
        \sum_{a\in C_i}z_a^2
&&\text{(\(|C_i|\ge1\) exactly when \(i\in S\))}\\
&\quad\ge\sum_{i\in S}\bigl((A\boldsymbol w)_i+\lambda_n(A)w_i-\varepsilon\bigr)
        \sum_{a\in C_i}z_a^2
&&\text{(by \eqref{eq:weight-error})}\\
&\quad=\sum_{i\in S}(m-\varepsilon)\sum_{a\in C_i}z_a^2
&&\text{(by \eqref{eq:stationary})}\\
&\quad=(m-\varepsilon)\|\boldsymbol z\|^2.
\end{align*}
As \(\boldsymbol z\) was arbitrary, the Rayleigh principle and
Theorem~\ref{thm:signless} give
\[
m-\varepsilon\le \frac{\qmin(H_r)}{N_r}\le \frac{7}{50}.
\]
Letting \(\varepsilon\) tend to zero and using \eqref{eq:lower} gives
\begin{equation}\label{eq:upper}
\frac{\lambda_1(A)+\lambda_n(A)}{n}\le m\le\frac{7}{50}.
\end{equation}
This proves \eqref{eq:goal}.

To prove necessity in the equality statement, suppose that
\(\lambda_1(A)+\lambda_n(A)=7n/50\). By \eqref{eq:lower} and \eqref{eq:upper},
equality holds in Cauchy--Schwarz in \eqref{eq:lower}. Thus
\(p_i=1/n\) for every \(i\in V\). For every \(i\in V\),
\[
\frac{\deg_G(i)}{n}
=(A\boldsymbol p)_i
=\lambda_1(A)p_i
=\frac{\lambda_1(A)}{n}.
\]
Hence \(G\) is regular. For a regular graph of degree \(d\), we have
\(\lambda_1(A)=d\) and \(Q_G=dI+A\). Therefore
\begin{equation}\label{eq:regular}
\qmin(G)=d+\lambda_n(A)=\lambda_1(A)+\lambda_n(A).
\end{equation}
By the equality characterization in \cite[Theorem~1 and Section~5]{CCZ-revised},
\(G\) is isomorphic to a balanced blow-up of the Higman--Sims graph.

Conversely, every balanced blow-up of the Higman--Sims graph is regular
and attains equality in Theorem~\ref{thm:signless}
\cite[Theorem~2]{CCZ}. Equation~\eqref{eq:regular} then gives
equality in \eqref{eq:goal}. This finishes the proof.
\end{proof}

\section*{Statement on the use of generative AI tools}

The authors used GPT-6.2 Sol in the preparation of this work,
including the development of proof arguments, the checking of
intermediate steps, and the drafting and revision of the manuscript and its
LaTeX source. All mathematical results, arguments, and proofs were
independently reviewed and verified by the authors, who take full
responsibility for the accuracy and content of this work.

\section*{Acknowledgements}

This work is partly supported by the National Natural Science Foundation of China (No.12371354, W2521102), the Montenegrin-Chinese Science and Technology Cooperation Project (No.4-3)  and  the Science and Technology Commission of Shanghai Municipality (No.25LN3200600).


\begin{thebibliography}{9}

\bibitem{AKP}
A. Abiad, H. Kumar, and S. Pragada,
\emph{Localization of the Caro--Wei bound and its applications to bipartiteness},
\href{https://arxiv.org/abs/2609.00210}{arXiv:2609.00210}, 2026.

\bibitem{BCLNV}
J. Balogh, F.~C. Clemen, B. Lidick\'y, S. Norin, and J. Volec,
\emph{The spectrum of triangle-free graphs},
SIAM J. Discrete Math. \textbf{37} (2023), 1173--1179.
\href{https://doi.org/10.1137/22M150767X}{doi:10.1137/22M150767X}.

\bibitem{Brandt}
S. Brandt,
\emph{The local density of triangle-free graphs},
Discrete Math. \textbf{183} (1998), 17--25.
\href{https://doi.org/10.1016/S0012-365X(97)00074-5}{doi:10.1016/S0012-365X(97)00074-5}.

\bibitem{CCZ}
D. Cai, Z. Chen, and X.-D. Zhang,
\emph{A sharp bound for the least signless Laplacian eigenvalue of
triangle-free graphs},
\href{https://arxiv.org/abs/2610.14503v1}{arXiv:2610.14503v1}, 2026.

\bibitem{CCZ-revised}
D. Cai, Z. Chen, and X.-D. Zhang,
\emph{A sharp bound for the least signless Laplacian eigenvalue of
triangle-free graphs},
\href{https://github.com/Diudiutse/triangle-free-signless-laplacian/blob/a686eab8f50ace7149192f0e349a20d4af6287d3/paper/main.pdf}{revised manuscript}, 2026.

\end{thebibliography}
\end{document}